\documentclass[11pt]{article}

\usepackage{arxiv}
\usepackage{amsmath,amssymb,amsthm,mathtools,bm}
\usepackage{algorithm}
\usepackage{float}
\usepackage{aliascnt}
\usepackage[noend]{algpseudocode}
\usepackage{booktabs,tabularx,array,multirow}
\usepackage{enumitem}
\usepackage{natbib}
\usepackage{xcolor}
\usepackage{microtype}
\usepackage{hyperref}
\usepackage{url}
\usepackage{xspace}

\hypersetup{
  colorlinks=true,
  linkcolor=blue!55!black,
  citecolor=blue!55!black,
  urlcolor=blue!55!black,
  pdftitle={Optimal Accuracy Dependence for Markovian Fixed-Point Computation in Banach Spaces},
  pdfauthor={Dhruv Sarkar and Vaneet Aggarwal},
  pdfkeywords={non-expansive mappings, Markovian sampling, Banach spaces, fixed-point computation, empirical operator reconstruction}
}

\newtheorem{theorem}{Theorem}[section]

\newaliascnt{lemma}{theorem}
\newtheorem{lemma}[lemma]{Lemma}
\aliascntresetthe{lemma}

\newaliascnt{proposition}{theorem}
\newtheorem{proposition}[proposition]{Proposition}
\aliascntresetthe{proposition}

\newaliascnt{corollary}{theorem}
\newtheorem{corollary}[corollary]{Corollary}
\aliascntresetthe{corollary}

\newaliascnt{claim}{theorem}

\aliascntresetthe{claim}

\theoremstyle{definition}
\newaliascnt{assumption}{theorem}
\newtheorem{assumption}[assumption]{Assumption}
\aliascntresetthe{assumption}

\newaliascnt{definition}{theorem}

\aliascntresetthe{definition}

\theoremstyle{remark}
\newaliascnt{remark}{theorem}
\newtheorem{remark}[remark]{Remark}
\aliascntresetthe{remark}

\newaliascnt{example}{theorem}

\aliascntresetthe{example}

\usepackage[nameinlink,capitalize,noabbrev]{cleveref}

\crefname{theorem}{Theorem}{Theorems}
\Crefname{theorem}{Theorem}{Theorems}
\crefname{lemma}{Lemma}{Lemmas}
\Crefname{lemma}{Lemma}{Lemmas}
\crefname{proposition}{Proposition}{Propositions}
\Crefname{proposition}{Proposition}{Propositions}
\crefname{corollary}{Corollary}{Corollaries}
\Crefname{corollary}{Corollary}{Corollaries}
\crefname{claim}{Claim}{Claims}
\Crefname{claim}{Claim}{Claims}
\crefname{assumption}{Assumption}{Assumptions}
\Crefname{assumption}{Assumption}{Assumptions}
\crefname{definition}{Definition}{Definitions}
\Crefname{definition}{Definition}{Definitions}
\crefname{remark}{Remark}{Remarks}
\Crefname{remark}{Remark}{Remarks}
\crefname{example}{Example}{Examples}
\Crefname{example}{Example}{Examples}
\crefname{algorithm}{Algorithm}{Algorithms}
\Crefname{algorithm}{Algorithm}{Algorithms}

\newcolumntype{L}[1]{>{\raggedright\arraybackslash}p{#1}}
\newcolumntype{Y}{>{\raggedright\arraybackslash}X}

\newcommand{\R}{\mathbb R}
\newcommand{\E}{\mathbb E}
\newcommand{\Pp}{\mathbb P}

\newcommand{\cX}{\mathcal X}

\newcommand{\cF}{\mathcal F}
\newcommand{\cE}{\mathcal E}
\newcommand{\eps}{\varepsilon}
\newcommand{\del}{\delta}
\newcommand{\Fix}{\operatorname{Fix}}

\newcommand{\supp}{\operatorname{supp}}
\newcommand{\TV}{\mathrm{TV}}
\newcommand{\KL}{\mathrm{KL}}
\newcommand{\Ber}{\operatorname{Ber}}

\newcommand{\clip}{\operatorname{clip}}
\newcommand{\one}{\mathbf 1}
\newcommand{\norm}[1]{\left\lVert #1\right\rVert}
\newcommand{\abs}[1]{\left\lvert #1\right\rvert}

\newcommand{\defeq}{\mathrel{:=}}
\newcommand{\widetO}{\widetilde O}

\newcommand{\ERT}{\textsc{ERT}\xspace}
\newcommand{\Sset}{\mathsf S}
\newcommand{\pimin}{\pi_{\min}}
\newcommand{\Cmix}{C_{\mathrm{mix}}}
\newcommand{\chiPi}{\chi_{\pi}}

\newcommand{\Bball}{\mathbb B}

\title{Optimal Accuracy Dependence for Markovian Fixed-Point Computation in Banach Spaces}
\date{August 31, 2026}
\renewcommand{\today}{August 31, 2026}

\author{%
  Dhruv Sarkar\textsuperscript{1} \quad
  Vaneet Aggarwal\textsuperscript{2} \\[3pt]
  \normalfont\small\textsuperscript{1}Massachusetts Institute of Technology, Cambridge, MA \\[-1pt]
  \normalfont\small\textsuperscript{2}Purdue University, West Lafayette, IN \\[2pt]
  \normalfont\small\texttt{dhruv.sarkar@mit.edu} \quad
  \texttt{vaneet@purdue.edu} \\[2pt]
}

\begin{document}
\maketitle

\begin{abstract}
We study approximate fixed-point computation for a non-expansive operator on an arbitrary Banach space from one continuing finite-state Markov chain. In the exact-state oracle model, the mean operator is the stationary mixture $Tx=\sum_s\pi(s)H(x,s)$, and observing state $s$ allows exact evaluation of the deterministic component map $H(\cdot,s)$ at chosen query points. We propose a two-phase method that estimates the stationary law, reconstructs the empirical operator through support-cover blocks, and runs a Tikhonov-regularized recursion whose successive displacements contract in the original norm. The method attains $\widetilde O(\eps^{-2})$ transition complexity in expectation and with high probability, including in nonsmooth sup and block-sup geometries. Matching $\Omega(\eps^{-2})$ lower bounds hold for arbitrary adaptive randomized algorithms, both for target-$\eps$ expected residual and at any fixed failure probability $\del<3/8$. Thus the optimal accuracy exponent is $2$ for finite observable state spaces with exact conditional component maps.
\end{abstract}


\section{Introduction}

Fixed-point iterations are a common language for stochastic approximation, dynamic programming, reinforcement learning, monotone inclusions, and operator splitting. In many of these problems the natural update map is non-expansive rather than contractive. Examples include metric projections, proximal maps, and resolvents in Hilbert spaces \citep{bauschke2017}, Halpern and Krasnosel'skii--Mann iterations \citep{halpern1967,wittmann1992,lieder2021}, and average-reward Bellman operators studied in sup norms or normalized span formulations \citep{tsitsiklisVanRoy1999,abounadiBertsekasBorkar2001}. In this setting fixed points may be nonunique and stochastic errors are not automatically attenuated, making the fixed-point residual the natural finite-time criterion:
\begin{equation}
\norm{x-Tx}\le\eps.
\label{eq:target-intro}
\end{equation}

We study this problem when the data arrive along one continuing Markov trajectory. Markovian observations arise throughout stochastic approximation and reinforcement learning, and their finite-time analysis must account for temporal dependence and nonstationary initialization \citep{kushnerYin2003,borkar2008,srikantYing2019,chen2024,blaserZhang2026}. Let $(Y_t)_{t\ge0}$ be a finite exogenous Markov chain with invariant law $\pi$, and suppose
\begin{equation}
Tx=\sum_{s\in\Sset}\pi(s)H(x,s).
\label{eq:mean-operator-intro}
\end{equation}
The chain is never restarted. Whenever $Y_t=s$ is observed, the algorithm may evaluate the deterministic component map $H(\cdot,s)$ at query points chosen before that observation. This is the same-state multi-point information structure used by recursive variance-reduction methods: a common observed state can serve as a control variate across two nearby query points \citep{cai2022,kayaEtAl2026}.

The closest general result is the Markovian PAGE--Halpern analysis of \citet{kayaEtAl2026}. It preserves a single continuing trajectory, controls Markovian block errors through a Poisson equation, and obtains $\widetilde O(\eps^{-3})$ transition complexity in arbitrary finite-dimensional Banach geometries. This includes the sup and block-sup norms that are important in reinforcement learning. Related i.i.d. stochastic Halpern results obtain the same third-power behavior under broad oracle assumptions, while sharper rates require additional operator structure or samplewise regularity \citep{bravoContreras2026,cai2022,diakonikolas2026}. These results leave a basic question:

\begin{quote}
Is the exponent $3$ an unavoidable price of non-expansive fixed-point computation in a nonsmooth Banach geometry, or is it a consequence of maintaining a stochastic operator estimate throughout the recursion?
\end{quote}

Our answer is that the third power is not intrinsic to the finite-state exact-state model in \eqref{eq:mean-operator-intro}. The key observation is structural. Conditional on the Markov state, $H(x,s)$ is exact; the only unknown object in the mixture defining $T$ is the stationary law $\pi$. Rather than propagating vector-valued stochastic errors through a non-expansive iteration, we first estimate the mixture weights and then remove stochasticity from the fixed-point phase.

Let $q$ be the empirical occupation law of an initial trajectory segment and define
\begin{equation}
T_qx\defeq\sum_{s\in\Sset}q(s)H(x,s).
\label{eq:empirical-operator-intro}
\end{equation}
The correct discrepancy between $q$ and $\pi$ is the weighted chi-square distance
\begin{equation}
\chiPi(q,\pi)
\defeq
\left(\sum_{s\in\Sset}\frac{(q(s)-\pi(s))^2}{\pi(s)}\right)^{1/2}.
\label{eq:chi-intro}
\end{equation}
Under the stationary pointwise and same-state difference moment conditions used by variance-reduced stochastic fixed-point methods, scalar weighted Cauchy--Schwarz gives, for generated query points and generated ordered pairs,
\begin{align}
\norm{T_qx-Tx}&\le \sigma\chiPi(q,\pi),
\label{eq:point-perturb-intro}\\
\norm{(T_q-T)x-(T_q-T)z}
&\le L\chiPi(q,\pi)\norm{x-z}.
\label{eq:diff-perturb-intro}
\end{align}
The first inequality controls the statistical bias of the reconstructed operator. The second shows that $T_q$ may be slightly expansive along generated pairs, but only by the amount $L\chiPi(q,\pi)$.

We absorb this empirical expansiveness through Tikhonov regularization. Given an anchor $x_0$ and $\lambda>0$, define
\begin{equation}
G_q(x)\defeq\frac{T_qx+\lambda x_0}{1+\lambda}.
\label{eq:tikhonov-map-intro}
\end{equation}
The difference assumption is imposed along generated queries, and every generated ordered pair $(x,z)$ obeys
\begin{equation}
\norm{G_q(x)-G_q(z)}
\le
\frac{1+L\chiPi(q,\pi)}{1+\lambda}\norm{x-z}.
\label{eq:generated-pair-contraction-intro}
\end{equation}
If $L\chiPi(q,\pi)<\lambda$, the factor is below one. Applying \eqref{eq:generated-pair-contraction-intro} to successive iterates yields contraction of their displacements directly in the native norm. The empirical-recursion phase uses exact evaluations of $T_q$: the algorithm holds the current query point fixed and advances the chain until every state in the empirical support appears at a prescribed checkpoint. One observation of each support state determines the finite sum in \eqref{eq:empirical-operator-intro}.

This leads to the following qualitative guarantee. For every target $\eps>0$, the proposed method returns $\widehat x$ satisfying
\[
\E\norm{\widehat x-T\widehat x}\le\eps
\]
using, up to logarithmic factors,
\[
O\!\left(
\frac{U^2m(\sigma+RL)^2}{\pimin\eps^2}
+
\frac{t_{\mathrm{cov}}R}{\pimin\eps}
\right)
\]
Markov transitions. Here $m$ bounds the number of states, $\pimin$ is a lower bound on stationary masses, $U$ is a mixing-dependent Poisson constant, $t_{\mathrm{cov}}$ is a checkpoint spacing, and $R$ bounds the distance from the anchor to a fixed point. We also prove a high-probability result with the same leading exponent and matching $\Omega(\eps^{-2})$ lower bounds for arbitrary adaptive randomized algorithms, both at constant confidence and for target-$\eps$ expected residual. The full class contains one-dimensional constant operators for which fixed-point computation reduces to stationary-mean estimation, so the exponent is minimax optimal over the full Banach class.

The technical novelty is the separation of the statistical and geometric tasks. A scalar Poisson argument controls the empirical stationary law; weighted Cauchy--Schwarz converts that scalar error into pointwise and difference perturbation bounds along the generated trajectory; deterministic support-cover blocks make the empirical operator exactly evaluable; and a native-norm Tikhonov recursion makes successive generated displacements contract despite the empirical loss of non-expansiveness. A one-step lookahead identity then separates the final residual into an iteration term, a regularization term, and an empirical-law term.

\paragraph{Contributions.}
Our contributions are fourfold. First, we introduce a two-phase empirical-reconstruction algorithm for non-expansive fixed-point computation in arbitrary Banach spaces. Second, we prove $\widetilde O(\eps^{-2})$ transition complexity in expectation and with high probability, improving the leading target-accuracy exponent of the closest general Banach Markovian guarantee from $3$ to $2$ in the same finite-state exact-state information model. Third, the high-probability analysis is geometry-free because all stochastic concentration is scalar and precedes the Banach recursion. Fourth, we prove matching constant-confidence and expected-residual information-theoretic lower bounds for unrestricted adaptive algorithms with same-state multi-point access.

\section{Related Work}

\paragraph{Non-expansive fixed-point methods.}
Halpern and Krasnosel'skii--Mann iterations are classical schemes for non-expansive fixed-point problems \citep{halpern1967,wittmann1992,lieder2021,bauschke2017}. Quantitative residual estimates connect these methods to monotone inclusions and variational inequalities \citep{diakonikolas2020}. Under stochastic evaluations, \citet{bravoCominetti2024} analyze Krasnosel'skii--Mann iterations, while \citet{bravoContreras2026} study stochastic Halpern iteration in finite-dimensional normed spaces. Their explicit bounded-variance construction has $\widetilde O(\eps^{-5})$ oracle complexity, and they establish an $\Omega(\eps^{-3})$ lower bound for a broad single-point linear-span class.

\paragraph{Variance reduction and Markovian Halpern iteration.}
Same-sample differences parallel the common-random-number structure used by SVRG, SARAH, SPIDER, and PAGE \citep{johnsonZhang2013,nguyen2017,fang2018,li2021}. \citet{cai2022} combine recursive variance reduction with stochastic Halpern iteration for cocoercive monotone inclusions. In the continuing-trajectory setting, \citet{kayaEtAl2026} combine Poisson-equation block estimates with a recursive PAGE estimator. They obtain $O(\eps^{-3})$ transitions in Hilbert space and $\widetO(\eps^{-3})$ in general finite-dimensional Banach spaces, together with a high-probability Banach guarantee based on an auxiliary smooth norm. Their theorem is the closest comparison to ours.

\paragraph{Stochastic fixed points in Banach spaces.}
\citet{diakonikolas2026} develop a high-probability gradual Halpern framework for quadratically smoothable Banach spaces. Under a Lipschitz-in-expectation oracle, the non-expansive rate is $\widetO(\eps^{-3})$; under the stronger condition of samplewise non-expansiveness, it improves to $\widetO(\eps^{-2})$. \citet{iiduka2026} analyze increasing-mini-batch stochastic Halpern iteration, while \citet{pischkePowell2026} obtain quantitative asymptotic-regularity guarantees for a generalized stochastic Halpern--Mann scheme. Our rate instead follows from finite observable states and exact conditional component maps, rather than samplewise non-expansiveness or smoothability of the working norm.

\paragraph{Markovian stochastic approximation.}
Poisson-equation and ODE methods are standard tools for stochastic approximation with Markovian observations \citep{kushnerYin2003,borkar2008,benveniste2012}. Finite-time analyses include linear stochastic approximation, temporal-difference learning, contractive maps in arbitrary norms, and non-expansive recursions \citep{srikantYing2019,chen2020,chen2024,haqueMaguluri2025,blaserZhang2026}. Our proof also uses a Poisson equation, but only for scalar state indicators. Once the empirical occupation law has been estimated, the fixed-point phase is deterministic on the good event.

\paragraph{Single-trajectory statewise constructions.}
Finite-state occupation and hitting-time concentration are classical \citep{lezaud1998,paulin2015}. In reinforcement learning, return-time and state-conditional constructions exploit repeated visits along a single trajectory. For example, \citet{leeRyuAggarwal2026} obtain a $\widetO(\eps^{-2})$ single-trajectory guarantee for weakly communicating average-reward MDPs by using Bellman-specific structure. Our result is operator-theoretic: it reconstructs a finite empirical mixture of exact component maps and then runs a regularized empirical recursion.

\begin{table}[t]
\centering
\caption{Closest comparisons. Rates show the leading dependence on the target residual $\eps$, suppressing logarithmic and fixed problem-dependent factors.}
\label{tab:comparison}
\footnotesize
\setlength{\tabcolsep}{4pt}
\renewcommand{\arraystretch}{1.12}
\begin{tabularx}{\textwidth}{@{}L{2.45cm}L{5.20cm}L{1.70cm}Y@{}}
\toprule
Work & Setting & Rate & Main distinction \\
\midrule
\citet{bravoContreras2026} & Finite-dimensional normed space; i.i.d. single-point bounded-variance oracle & $\widetO(\eps^{-5})$ & General norm; $\Omega(\eps^{-3})$ lower bound for a linear-span class \\
\citet{diakonikolas2026} & Quadratically smoothable Banach space; i.i.d. Lipschitz-in-expectation or samplewise non-expansive oracle & $\widetO(\eps^{-3})$ or $\widetO(\eps^{-2})$ & High probability; exponent $2$ uses samplewise non-expansiveness \\
\citet{kayaEtAl2026} & General finite-dimensional Banach space; continuing finite-state exact-state multi-point oracle & $\widetO(\eps^{-3})$ & Streaming PAGE--Halpern; native-norm residual \\
This paper & Arbitrary Banach space; same continuing finite-state exact-state multi-point model & $\widetO(\eps^{-2})$ & Two-phase empirical reconstruction; support-cover evaluations \\
\bottomrule
\end{tabularx}
\end{table}

Our method learns the stationary mixture weights once and then evaluates the empirical operator exactly. This architectural change improves the transition exponent from $3$ to $2$ in the finite-state exact-state model; support storage and cover blocks determine the accompanying state-space dependence.

\section{Model and Assumptions}
\label{sec:model}

We formalize the Banach-space fixed-point problem, the continuing Markov oracle, and the cost model. The assumptions match the finite-state same-state oracle used in Markovian variance-reduction analyses.

Let $(\cX,\norm{\cdot})$ be a real Banach space. The performance criterion is the residual $\norm{x-Tx}$ in the same norm in which the operator is non-expansive.

\begin{assumption}[Non-expansive mean operator]
\label{ass:nonexpansive}
The map $T:\cX\to\cX$ satisfies
\begin{equation}
\norm{Tx-Tz}\le\norm{x-z},
\qquad x,z\in\cX,
\label{eq:nonexpansive}
\end{equation}
and $\Fix(T)\neq\varnothing$.
\end{assumption}

Non-expansiveness is the standard geometry for Halpern and Krasnosel'skii--Mann fixed-point theory \citep{halpern1967,wittmann1992,lieder2021,bauschke2017}. In Hilbert spaces it includes metric projections, proximal maps, resolvents, and averaged splitting operators; it also includes Bellman-type maps on sup-norm spaces and normalized or quotient spaces associated with span seminorms. The theory allows multiple fixed points and requires neither strict contraction nor differentiability.

Fix an anchor $x_0\in\cX$. The algorithm uses a scale controlling the distance from the anchor to at least one solution.

\begin{assumption}[Anchor-to-solution radius]
\label{ass:radius}
There exist $R>0$ and $x^\star\in\Fix(T)$ such that
\begin{equation}
\norm{x^\star-x_0}\le R.
\label{eq:radius}
\end{equation}
\end{assumption}

The radius $R$ is the tuning scale for the anchored recursion, analogous to the initial-distance parameters used in stochastic fixed-point complexity bounds \citep{bravoContreras2026,kayaEtAl2026}. The regularization and radial safeguard control the generated iterates.

Let $(Y_t)_{t\ge0}$ be a time-homogeneous Markov chain on a finite set $\Sset$. We assume a known upper bound $m\ge|\Sset|$, but the state labels themselves need not be known before they are observed.

\begin{assumption}[Exogenous finite-state Markov chain]
\label{ass:chain}
The chain is irreducible, aperiodic, and exogenous to the algorithm. Its invariant distribution is $\pi$. There are known constants $\Cmix\ge1$, $\rho\in(0,1)$, and $\pimin>0$ such that
\begin{equation}
\sup_{s\in\Sset}\norm{P^t(s,\cdot)-\pi}_{\TV}
\le \Cmix\rho^t,
\qquad t\ge0,
\qquad
\min_{s\in\Sset}\pi(s)\ge\pimin.
\label{eq:mixing}
\end{equation}
The transition matrix $P$ and the stationary law $\pi$ are not revealed to the algorithm.
\end{assumption}

Every finite irreducible aperiodic chain satisfies geometric total-variation mixing with instance-dependent constants. This exogenous Markov model is standard in finite-time stochastic approximation and temporal-difference learning \citep{kushnerYin2003,borkar2008,srikantYing2019,chen2024,blaserZhang2026}. The lower bound $\pimin$ converts coordinatewise occupation estimates into a weighted chi-square bound and determines the state-cover schedule.

We use the convention $\norm{\nu-\nu'}_{\TV}=\sup_A\abs{\nu(A)-\nu'(A)}$.

\begin{assumption}[Exact-state multi-point oracle]
\label{ass:oracle}
There is a deterministic map $H:\cX\times\Sset\to\cX$, Borel measurable in its first argument for every $s\in\Sset$, such that
\begin{equation}
Tx=\sum_{s\in\Sset}\pi(s)H(x,s).
\label{eq:mean-operator}
\end{equation}
Whenever $Y_t=s$ is observed, the algorithm may evaluate $H(x,s)$ and $H(z,s)$ at up to two query points chosen before that observation. Markov transitions are the primary cost; the number of evaluations of $H$ is reported separately.
\end{assumption}

This is the oracle $H(x,Y_t)$ used in same-state Markovian PAGE constructions \citep{kayaEtAl2026}. The state $s$ may encode all randomness needed to evaluate a component operator; for example, $H(x,s)=A(s)x+b(s)$ or a deterministic Bellman sample associated with a fully specified transition tuple. Exact-state access means that, once $Y_t=s$ is observed, the deterministic map $x\mapsto H(x,s)$ can be evaluated exactly at the chosen query points. Oracles with additional conditional noise require an inner component-estimation step.

Let $\zeta$ denote the algorithm's internal random seed, independent of the Markov chain, and let $\cF_t$ be generated by $\zeta$, the states $Y_0,\dots,Y_t$, and all oracle responses through time $t$. Query points used at time $t\ge1$ are $\cF_{t-1}$-measurable. Exogeneity gives
\[
\Pp(Y_{t+1}\in\cdot\mid\cF_t)=P(Y_t,\cdot)
\]
almost surely. Every stopping time used below is with respect to this filtration and is almost surely finite. A generated query point is any point at which the oracle is evaluated, and a generated ordered query pair is an ordered pair evaluated at the same observed state.

The final assumption controls the stationary dispersion of component values and the variance of same-state differences.

\begin{assumption}[Generated-query point and difference moments]
\label{ass:regularity}
There exist $\sigma,L\ge0$ such that, almost surely, every generated query point $x$ satisfies
\begin{equation}
\sum_{s\in\Sset}\pi(s)\norm{H(x,s)-Tx}^2\le\sigma^2,
\label{eq:point-moment}
\end{equation}
and every generated ordered query pair $(x,z)$ satisfies
\begin{equation}
\sum_{s\in\Sset}\pi(s)
\norm{H(x,s)-H(z,s)-(Tx-Tz)}^2
\le L^2\norm{x-z}^2.
\label{eq:diff-moment}
\end{equation}
\end{assumption}

Pointwise finite second moments are standard in stochastic fixed-point and stochastic-approximation analyses \citep{bravoContreras2026,chen2020,chen2024}. The centered difference condition is the common-random-number regularity behind recursive variance reduction; closely related assumptions appear in stochastic monotone-inclusion and Markovian PAGE analyses \citep{cai2022,kayaEtAl2026}. For affine components $H(x,s)=A(s)x+b(s)$, the centered difference is $(A(s)-\bar A)(x-z)$, so $L^2$ is controlled by the stationary second moment of $A(s)-\bar A$. The bounds are required along generated query points and same-state ordered pairs.

\begin{remark}[Finite-dimensional Euclidean-output formulation]
\label{rem:norm-comparison}
Let $\cX=\R^d$ carry an arbitrary working norm and define
\[
\mu_{\norm{\cdot}}\defeq\sup_{v\ne0}\frac{\norm{v}}{\norm{v}_2}.
\]
Suppose \eqref{eq:point-moment}--\eqref{eq:diff-moment} hold with output norm $\norm{\cdot}_2$, constants $\sigma_T,L_T$, and input displacement still measured in $\norm{\cdot}$. Then \cref{ass:regularity} holds with
\begin{equation}
\sigma=\mu_{\norm{\cdot}}\sigma_T,
\qquad
L=\mu_{\norm{\cdot}}L_T.
\label{eq:norm-compare-constants}
\end{equation}
This norm comparison directly instantiates the theorem under the finite-dimensional Banach oracle of \citet{kayaEtAl2026}.
\end{remark}

For a probability vector $q$ on $\Sset$, define
\begin{equation}
\chiPi(q,\pi)
\defeq
\left(\sum_{s\in\Sset}\frac{(q(s)-\pi(s))^2}{\pi(s)}\right)^{1/2},
\qquad
T_qx\defeq\sum_{s\in\Sset}q(s)H(x,s).
\label{eq:chi-and-Tq}
\end{equation}
The transition count is denoted by $N_{\mathrm{tr}}$, and $N_H$ denotes the number of exact state-conditional evaluations of $H$. We report both quantities. In accuracy-exponent statements, $\widetO$ suppresses logarithmic factors and treats the problem and chain parameters as fixed.

For $r>0$, write $\Bball(x_0,r)\defeq\{x\in\cX:\norm{x-x_0}\le r\}$ and define the radial safeguard
\begin{equation}
\clip_{x_0,r}(x)
\defeq
x_0+
\min\left\{1,\frac{r}{\norm{x-x_0}}\right\}(x-x_0),
\label{eq:clip}
\end{equation}
with the natural convention at $x=x_0$. The safeguard is inactive on the high-probability event and bounds the output on its complement for the expectation guarantee.

\section{The Proposed Algorithm}
\label{sec:algorithm}

The algorithm is built around one separation principle: estimate the stationary mixture once, then run a deterministic empirical recursion. This avoids carrying a vector-valued stochastic estimator through a non-expansive Banach recursion.

\paragraph{Phase I: estimate the stationary mixture.}
From an initial block of $M$ consecutive states, form the empirical occupation law
\begin{equation}
q(s)\defeq\frac1M\sum_{t=1}^M\one\{Y_t=s\},
\qquad
\widehat\Sset\defeq\supp(q).
\label{eq:q-empirical}
\end{equation}
Only labels in the empirical support $\widehat\Sset$ are used afterward. If $\chiPi(q,\pi)\le a$, then the pointwise and difference moment assumptions imply
\begin{equation}
\norm{T_qx-Tx}\le\sigma a,
\qquad
\norm{T_qx-T_qz}\le(1+La)\norm{x-z}
\label{eq:algorithm-perturb-preview}
\end{equation}
for every generated point and successive generated pair. The first term is a residual bias; the second quantifies the small empirical loss of non-expansiveness.

\paragraph{Phase II: evaluate the empirical operator exactly.}
At a query point $x$, the algorithm holds $x$ fixed and advances the same Markov chain through a deterministic cover block. It initializes an uncovered set with $\widehat\Sset$ and inspects $J$ checkpoints separated by $t_{\mathrm{cov}}$ transitions. At the first occurrence of each label $s\in\widehat\Sset$, it records $H(x,s)$ and removes $s$ from the uncovered set. Repeated occurrences trigger no additional evaluations, and visits between checkpoints are ignored. If the set is empty after the $J$ checkpoints, then
\begin{equation}
T_qx=\sum_{s\in\widehat\Sset}q(s)H(x,s)
\label{eq:exact-Tq}
\end{equation}
is known exactly. No vector-valued sampling error remains in the anchored empirical update.

For every iteration after the first, the first occurrence of each label triggers evaluations at both the current and preceding iterates at that same checkpoint. The preceding-iterate value is deliberately queried again at the current checkpoint, so $(z_k,z_{k-1})$ is an explicit same-state generated pair covered by \eqref{eq:diff-moment}; this adds component evaluations but no Markov transitions. Thus the algorithm uses at most two same-state queries per newly covered label and records each required component exactly once per block.

\paragraph{Phase III: regularize the empirical map.}
The empirical operator can be slightly expansive along generated pairs because $q\neq\pi$. We compensate through the anchored map
\begin{equation}
G_q(x)\defeq\frac{T_qx+\lambda x_0}{1+\lambda}.
\label{eq:Gq}
\end{equation}
For every generated ordered pair $(x,z)$, \eqref{eq:algorithm-perturb-preview} gives
\begin{equation}
\norm{G_q(x)-G_q(z)}
\le
\frac{1+La}{1+\lambda}\norm{x-z}.
\label{eq:Gq-generated-pair}
\end{equation}
When $La<\lambda$, this factor is below one. Applied to the generated pairs $(z_k,z_{k-1})$, \eqref{eq:Gq-generated-pair} contracts successive displacements. The regularization introduces a bias of order $\lambda R$, while the empirical law contributes a bias of order $\sigma a$; the schedule balances both at the target scale $\eps$.

\paragraph{Parameter schedule.}
The schedule below is for $A_R>0$; \cref{prop:degenerate-scale} handles $A_R=0$. If $\eps\ge2R$, the anchor is already accurate enough by non-expansiveness. Hence fix $0<\eps<2R$ and a confidence level $\del\in(0,1/2)$, and define
\begin{equation}
\lambda\defeq\frac{\eps}{16R},
\qquad
A_R\defeq\sigma+RL,
\qquad
 a\defeq\frac{\eps}{64A_R}.
\label{eq:lambda-a}
\end{equation}
The choice of $a$ ensures simultaneously that $\sigma a\le\eps/64$ and $La\le\lambda/4$. Let
\begin{equation}
U\defeq\frac{2\Cmix}{1-\rho},
\qquad
r\defeq a\sqrt{\frac{\pimin}{m}},
\label{eq:U-r}
\end{equation}
and choose the occupation length
\begin{equation}
M\defeq
\left\lceil
\max\left\{
\frac{4U}{r},
\frac{32U^2}{r^2}\log\frac{4m}{\del}
\right\}
\right\rceil.
\label{eq:M}
\end{equation}
The first term absorbs the boundary in the scalar Poisson decomposition; the second controls the martingale part and the union bound over states.

Next define the checkpoint spacing
\begin{equation}
t_{\mathrm{cov}}
\defeq
\min\left\{t\ge1:\Cmix\rho^t\le\frac{\pimin}{2}\right\}.
\label{eq:tcov}
\end{equation}
The number of regularized iterations is
\begin{equation}
K\defeq
\left\lceil
\frac{2}{\lambda}\log\frac{24R}{\eps}
\right\rceil,
\label{eq:K}
\end{equation}
and the number and total length of checkpoints in each cover block are
\begin{equation}
J\defeq
\left\lceil
\frac{2}{\pimin}\log\frac{2m(K+1)}{\del}
\right\rceil,
\qquad
B\defeq t_{\mathrm{cov}}J.
\label{eq:B}
\end{equation}
The schedule is causal: $M$ is determined by the accuracy needed for the empirical law, $K$ by the trajectory-wise contraction gap $\lambda$, and $B$ by the number of empirical-operator evaluations that must all succeed.

\begin{algorithm}[H]
\caption{Empirical-Reconstruction Tikhonov (\ERT)}
\label{alg:ert}
\begin{algorithmic}[1]
\Require Anchor $x_0$, target $\eps$, radius $R$, confidence $\del$, constants $\sigma,L,\Cmix,\rho,\pimin$, and state-count upper bound $m$, with $A_R=\sigma+RL>0$.
\State Compute $\lambda,a,M,t_{\mathrm{cov}},K,J,B$ from \eqref{eq:lambda-a}--\eqref{eq:B}.
\State Observe the next $M$ states, form $q$, and store $\widehat\Sset=\supp(q)$.
\State Set $z_0\gets x_0$.
\For{$k=0,1,\dots,K$}
  \State Set the uncovered labels $U_k\gets\widehat\Sset$.
  \For{$j=1,2,\dots,J$}
    \State Advance the chain by $t_{\mathrm{cov}}$ transitions and let $s$ be the checkpoint state.
    \If{$s\in U_k$}
      \State Evaluate $H(z_k,s)$; if $k\ge1$, also evaluate $H(z_{k-1},s)$ at this checkpoint.
      \State Remove $s$ from $U_k$.
    \EndIf
  \EndFor
  \If{$U_k\neq\varnothing$}
    \State \Return $x_0$ and declare a cover failure.
  \EndIf
  \State Form the exact value $T_qz_k=\sum_{s\in\widehat\Sset}q(s)H(z_k,s)$.
  \State $\widetilde z_{k+1}\gets (T_qz_k+\lambda x_0)/(1+\lambda)$.
  \State $z_{k+1}\gets\clip_{x_0,3R}(\widetilde z_{k+1})$.
\EndFor
\State \Return $\widehat x\gets z_K$ together with $T_qz_K$.
\end{algorithmic}
\end{algorithm}

The loop intentionally computes $z_{K+1}$ but returns $z_K$. This one-step lookahead gives an exact identity for $z_K-Tz_K$ in terms of the final displacement $z_{K+1}-z_K$, the Tikhonov bias, and the empirical-operator bias. It is the device that turns geometric contraction of successive iterates into a residual guarantee for the original non-expansive map.

\paragraph{Algorithmic novelty.}
Three ingredients drive the result. First, the weighted chi-square metric translates scalar occupation error into operator error under the same second-moment assumptions used by PAGE. Second, support-cover blocks convert the empirical mixture into an exactly evaluable operator, eliminating Banach-valued stochastic accumulation. Third, the Tikhonov gap dominates the empirical loss of non-expansiveness, so successive displacements contract in the native norm. All concentration is scalar and precedes the Banach recursion.

\begin{remark}[Unknown state labels and empirical support]
The algorithm never enumerates states that were absent from the occupation phase. It stores only $\widehat\Sset$ and covers that empirical support. The number $m$ is used only in confidence schedules and complexity bounds; a loose upper bound changes these bounds but not the state labels used by the implementation.
\end{remark}

\begin{remark}[Transition and component-evaluation costs]
\ERT is batch-like: each fixed-point step waits for the empirical support and uses at most $2|\widehat\Sset|$ component evaluations. This creates a tradeoff with streaming PAGE--Halpern methods, especially when $m$ is large or $\pimin$ is small. The theorem reports transition and component-evaluation complexities separately.
\end{remark}

\begin{proposition}[Degenerate statistical scale]
\label{prop:degenerate-scale}
Suppose \cref{ass:nonexpansive,ass:radius,ass:chain,ass:oracle,ass:regularity} hold and $A_R=\sigma+RL=0$. If $\eps\ge2R$, returning $x_0$ has residual at most $\eps$. If $0<\eps<2R$, set $\lambda=\eps/(16R)$ and $K$ as in \eqref{eq:K}. At each iteration, fix $z_k$, advance the chain by one transition, observe a state $s$, evaluate $H(z_k,s)$, and set
\[
z_{k+1}=\frac{H(z_k,s)+\lambda x_0}{1+\lambda}.
\]
Then the iterates remain in $\Bball(x_0,2R)$, and at every generated point $z_k$ one has $H(z_k,s)=Tz_k$ for every state $s$. The deterministic recursion returns $z_K$ satisfying
\[
\norm{z_K-Tz_K}\le\frac{5\eps}{24}<\eps
\]
after $K+1$ transitions and $K+1$ component evaluations.
\end{proposition}

\begin{proof}
Since $A_R=0$ and $\sigma,L\ge0$, we have $\sigma=L=0$. By \eqref{eq:point-moment} and the positivity of every stationary mass, $H(x,s)=Tx$ for every generated query point $x$ and every $s\in\Sset$. Thus one observed state gives an exact value of $T$ at each iteration.

The case $\eps\ge2R$ follows from \cref{lem:basic-deterministic}. Assume $0<\eps<2R$. Since $Tx^\star=x^\star$, induction gives
\[
\norm{z_{k+1}-x^\star}
\le
\frac{\norm{z_k-x^\star}+\lambda R}{1+\lambda}
\le R,
\qquad
\norm{z_k-x_0}\le2R.
\]

Let $d_k=z_k-z_{k-1}$. Then $\norm{d_1}\le2R$ and
\[
\norm{d_{k+1}}
\le
\frac{1}{1+\lambda}\norm{d_k}
\le
\left(1-\frac{\lambda}{2}\right)\norm{d_k},
\]
where the last inequality uses $\lambda<1/8$. Hence, by the definition of $K$,
\[
\norm{d_{K+1}}
\le
2R\exp(-\lambda K/2)
\le
\frac{\eps}{12}.
\]
The lookahead identity becomes
\[
z_K-Tz_K=-(z_{K+1}-z_K)+\lambda(x_0-z_{K+1}),
\]
so
\[
\norm{z_K-Tz_K}
\le
\frac{\eps}{12}+\frac{\eps}{16R}(2R)
=
\frac{5\eps}{24}.
\]
\end{proof}

The main upper-bound theorem below treats $A_R>0$.

\section{Guarantees and Optimality}
\label{sec:results}

We first establish the high-probability and expected-residual guarantees, then prove matching fixed-confidence and expected-residual lower bounds. The upper-bound proof follows the algorithm: occupation concentration, exact support-cover evaluation, empirical-operator perturbation, and native-norm Tikhonov dynamics.

\subsection{Upper guarantee}
\label{subsec:upper}

Temporal dependence enters through the following scalar Poisson-equation bound for the empirical occupation law.

\begin{lemma}[Weighted occupation concentration]
\label{lem:occupation-concentration}
Let $\tau$ be any almost surely finite stopping time, and define
\begin{equation}
q_{\tau,M}(s)\defeq\frac1M\sum_{t=1}^M\one\{Y_{\tau+t}=s\}.
\label{eq:q-stopping}
\end{equation}
Let $a>0$, set $r=a\sqrt{\pimin/m}$, and suppose
\begin{equation}
M\ge
\max\left\{
\frac{4U}{r},
\frac{32U^2}{r^2}\log\frac{4m}{\del}
\right\}.
\label{eq:M-lemma}
\end{equation}
Then, almost surely,
\begin{equation}
\Pp\!\left(
\chiPi(q_{\tau,M},\pi)\le a
\,\middle|\,
\cF_\tau
\right)
\ge1-\frac{\del}{2}.
\label{eq:chi-concentration}
\end{equation}
In particular, the empirical law $q$ in \eqref{eq:q-empirical} satisfies this bound.
\end{lemma}

\begin{proof}
Fix a state $s\in\Sset$ and define
\[
g_s(y)=\one\{y=s\}-\pi(s).
\]
Then $\sum_y\pi(y)g_s(y)=0$ and $\norm{g_s}_\infty\le1$. Define the scalar Poisson solution
\begin{equation}
\nu_s(y)\defeq\sum_{j=0}^{\infty}(P^jg_s)(y).
\label{eq:poisson-solution-inline}
\end{equation}
For every $y$ and $j\ge0$, the total-variation duality in \cref{lem:tv-duality} and \eqref{eq:mixing} give
\begin{align*}
\abs{(P^jg_s)(y)}
&=
\abs{\sum_z(P^j(y,z)-\pi(z))g_s(z)}\\
&\le2\norm{P^j(y,\cdot)-\pi}_{\TV}\norm{g_s}_\infty\\
&\le2\Cmix\rho^j.
\end{align*}
Hence the series in \eqref{eq:poisson-solution-inline} converges absolutely and uniformly, and
\begin{equation}
\norm{\nu_s}_\infty
\le\sum_{j=0}^{\infty}2\Cmix\rho^j
=
\frac{2\Cmix}{1-\rho}
=U.
\label{eq:nu-bound-inline}
\end{equation}
Uniform convergence permits termwise application of $P$, so $g_s=\nu_s-P\nu_s$.

Condition on $\cF_\tau$. By the strong Markov property, the future chain starts from the observed state $Y_\tau$ and evolves with transition matrix $P$. For $t=1,\dots,M$, let
\begin{equation}
D_{t,s}
\defeq
\nu_s(Y_{\tau+t})-(P\nu_s)(Y_{\tau+t-1}).
\label{eq:Dt-inline}
\end{equation}
Because
\[
\E[\nu_s(Y_{\tau+t})\mid\cF_{\tau+t-1}]
=(P\nu_s)(Y_{\tau+t-1}),
\]
$(D_{t,s})_{t=1}^M$ is a martingale-difference sequence conditional on $\cF_\tau$. Moreover, by \eqref{eq:nu-bound-inline},
\begin{equation}
\abs{D_{t,s}}
\le\norm{\nu_s}_\infty+\norm{P\nu_s}_\infty
\le2U.
\label{eq:D-bound-inline}
\end{equation}
Using $g_s=\nu_s-P\nu_s$,
\begin{align*}
g_s(Y_{\tau+t})
&=
\nu_s(Y_{\tau+t})-(P\nu_s)(Y_{\tau+t})\\
&=
D_{t,s}+(P\nu_s)(Y_{\tau+t-1})-(P\nu_s)(Y_{\tau+t}).
\end{align*}
Summing from $t=1$ to $M$ telescopes the boundary terms:
\begin{equation}
\sum_{t=1}^M g_s(Y_{\tau+t})
=
\sum_{t=1}^M D_{t,s}
+(P\nu_s)(Y_\tau)-(P\nu_s)(Y_{\tau+M}).
\label{eq:occupation-decomposition-inline}
\end{equation}
The boundary has absolute value at most $2U$. Since $Mr\ge4U$ by \eqref{eq:M-lemma}, the event
\[
\abs{\sum_{t=1}^M g_s(Y_{\tau+t})}>Mr
\]
implies
\[
\abs{\sum_{t=1}^M D_{t,s}}>\frac{Mr}{2}.
\]
The conditional Azuma--Hoeffding inequality in \cref{lem:conditional-azuma}, together with \eqref{eq:D-bound-inline}, therefore yields
\begin{align*}
&\Pp\!\left(
\abs{q_{\tau,M}(s)-\pi(s)}>r
\,\middle|\,
\cF_\tau
\right)\\
&\quad\le
2\exp\left(
-\frac{(Mr/2)^2}{2M(2U)^2}
\right)
=
2\exp\left(-\frac{Mr^2}{32U^2}\right)
\le
\frac{\del}{2m}.
\end{align*}
The last inequality follows from \eqref{eq:M-lemma}. A conditional union bound over at most $m$ states gives, with conditional probability at least $1-\del/2$,
\[
\max_{s\in\Sset}\abs{q_{\tau,M}(s)-\pi(s)}\le r.
\]
On this event, using $\pi(s)\ge\pimin$ and $|\Sset|\le m$,
\begin{align*}
\chiPi(q_{\tau,M},\pi)^2
&=
\sum_s\frac{(q_{\tau,M}(s)-\pi(s))^2}{\pi(s)}\\
&\le
\sum_s\frac{r^2}{\pimin}
\le
\frac{mr^2}{\pimin}
=a^2.
\end{align*}
Taking square roots proves \eqref{eq:chi-concentration}.
\end{proof}

The next lemma obtains simultaneous exact empirical-operator evaluations from deterministic cover blocks along the continuing chain.

\begin{lemma}[Simultaneous exact empirical-operator evaluation]
\label{lem:exact-cover}
Let $t_{\mathrm{cov}},J,B$ be defined by \eqref{eq:tcov} and \eqref{eq:B}. Conditional on the entire history before any cover block and on the empirical support $\widehat\Sset$, the probability that the block misses at least one state in $\widehat\Sset$ at all $J$ checkpoints is at most
\begin{equation}
m\exp\left(-\frac{J\pimin}{2}\right)
\le
\frac{\del}{2(K+1)}.
\label{eq:one-cover-inline}
\end{equation}
Consequently, with probability at least $1-\del/2$, every one of the $K+1$ empirical-operator evaluations in \cref{alg:ert} is exact.
\end{lemma}

\begin{proof}
Consider a cover block beginning at a stopping time $\tau$. Fix a checkpoint index $j\ge1$ and condition on $\cF_{\tau+(j-1)t_{\mathrm{cov}}}$. If the current state is $y$, then the Markov property gives
\[
\Pp\!\left(
Y_{\tau+jt_{\mathrm{cov}}}=s
\,\middle|\,
\cF_{\tau+(j-1)t_{\mathrm{cov}}}
\right)
=P^{t_{\mathrm{cov}}}(y,s).
\]
For the singleton event $\{s\}$,
\begin{align*}
P^{t_{\mathrm{cov}}}(y,s)
&\ge
\pi(s)-\norm{P^{t_{\mathrm{cov}}}(y,\cdot)-\pi}_{\TV}\\
&\ge
\pimin-\Cmix\rho^{t_{\mathrm{cov}}}
\ge
\frac{\pimin}{2},
\end{align*}
where the last inequality is the definition of $t_{\mathrm{cov}}$.

Fix $s\in\widehat\Sset$, and let $A_j$ denote the event that $s$ is absent from the first $j$ checkpoints. On $A_{j-1}$, the preceding conditional lower bound implies
\[
\Pp(A_j\mid\cF_{\tau+(j-1)t_{\mathrm{cov}}})
\le1-\frac{\pimin}{2}.
\]
Iterating conditional expectations gives
\[
\Pp(A_J\mid\cF_\tau)
\le
\left(1-\frac{\pimin}{2}\right)^J
\le
\exp\left(-\frac{J\pimin}{2}\right).
\]
A conditional union bound over $s\in\widehat\Sset$ and $|\widehat\Sset|\le m$ gives the first inequality in \eqref{eq:one-cover-inline}. The definition of $J$ gives the second.

For $k=0,\dots,K$, let $F_k$ be the event that the first $k$ cover blocks succeed and the $k$th attempted block fails. On the event that the first $k$ blocks succeed, the start $\tau_k$ of block $k$ is an almost surely finite stopping time, and the empirical law, query points, support, and block length are $\cF_{\tau_k}$-measurable. Writing $S_k$ for the event that the first $k$ blocks succeed, the conditional bound above therefore gives
\[
\Pp(F_k)
=
\E\!\left[
\one_{S_k}
\Pp(\text{block $k$ fails}\mid\cF_{\tau_k})
\right]
\le
\frac{\del}{2(K+1)}.
\]
The events $F_k$ cover every possible cover failure, so
\[
\Pp\left(\bigcup_{k=0}^K F_k\right)
\le
\sum_{k=0}^K\Pp(F_k)
\le
\frac{\del}{2}.
\]
On the complement, no attempted block fails, the algorithm completes all $K+1$ blocks, and each $T_qz_k$ is computed exactly from one recorded value $H(z_k,s)$ for every $s\in\widehat\Sset$.
\end{proof}

The occupation event is scalar, but the fixed-point error is Banach-valued. The following deterministic lemma is the bridge between them. It is the core geometry-free step of the paper.

\begin{lemma}[Empirical-operator perturbation on generated queries]
\label{lem:empirical-perturbation}
Let $q$ be any probability vector on $\Sset$. For every generated query point $x$ satisfying \eqref{eq:point-moment},
\begin{equation}
\norm{T_qx-Tx}\le\sigma\chiPi(q,\pi).
\label{eq:point-perturb}
\end{equation}
For every generated ordered pair $(x,z)$ satisfying \eqref{eq:diff-moment},
\begin{equation}
\norm{(T_q-T)x-(T_q-T)z}
\le
L\chiPi(q,\pi)\norm{x-z}.
\label{eq:diff-perturb}
\end{equation}
Consequently, for the same generated ordered pair,
\begin{equation}
\norm{T_qx-T_qz}
\le
\bigl(1+L\chiPi(q,\pi)\bigr)\norm{x-z}.
\label{eq:Tq-Lipschitz}
\end{equation}
In particular, on the event $\chiPi(q,\pi)\le a$,
\begin{equation}
\norm{T_qx-Tx}\le\delta_0,
\qquad
\norm{T_qx-T_qz}\le(1+\eta)\norm{x-z},
\label{eq:good-constants}
\end{equation}
where
\begin{equation}
\delta_0\defeq\sigma a\le\frac{\eps}{64},
\qquad
\eta\defeq La\le\frac{\eps}{64R}=\frac{\lambda}{4}.
\label{eq:delta-eta}
\end{equation}
\end{lemma}

\begin{proof}
Because both $q$ and $\pi$ are probability vectors,
\[
\sum_s(q(s)-\pi(s))=0.
\]
Therefore
\begin{align*}
T_qx-Tx
&=
\sum_s(q(s)-\pi(s))H(x,s)\\
&=
\sum_s(q(s)-\pi(s))(H(x,s)-Tx).
\end{align*}
The triangle inequality gives
\[
\norm{T_qx-Tx}
\le
\sum_s\abs{q(s)-\pi(s)}\norm{H(x,s)-Tx}.
\]
Insert factors $\sqrt{\pi(s)}$ and $1/\sqrt{\pi(s)}$, and apply scalar Cauchy--Schwarz:
\begin{align*}
\norm{T_qx-Tx}
&\le
\left(\sum_s\frac{(q(s)-\pi(s))^2}{\pi(s)}\right)^{1/2}
\left(\sum_s\pi(s)\norm{H(x,s)-Tx}^2\right)^{1/2}\\
&\le
\chiPi(q,\pi)\sigma.
\end{align*}
This proves \eqref{eq:point-perturb}.

For a generated pair $(x,z)$, the zero-sum identity similarly gives
\begin{align*}
&(T_q-T)x-(T_q-T)z\\
&\quad=
\sum_s(q(s)-\pi(s))\bigl(H(x,s)-H(z,s)\bigr)\\
&\quad=
\sum_s(q(s)-\pi(s))
\bigl(H(x,s)-H(z,s)-(Tx-Tz)\bigr).
\end{align*}
The triangle inequality and weighted Cauchy--Schwarz now yield
\begin{align*}
&\norm{(T_q-T)x-(T_q-T)z}\\
&\quad\le
\chiPi(q,\pi)
\left(
\sum_s\pi(s)
\norm{H(x,s)-H(z,s)-(Tx-Tz)}^2
\right)^{1/2}\\
&\quad\le
L\chiPi(q,\pi)\norm{x-z},
\end{align*}
which proves \eqref{eq:diff-perturb}. Finally,
\begin{align*}
\norm{T_qx-T_qz}
&\le
\norm{Tx-Tz}
+
\norm{(T_q-T)x-(T_q-T)z}\\
&\le
\bigl(1+L\chiPi(q,\pi)\bigr)\norm{x-z},
\end{align*}
using non-expansiveness of $T$.

On the event $\chiPi(q,\pi)\le a$, \eqref{eq:good-constants} follows from the preceding bounds. Since $a=\eps/[64(\sigma+RL)]$,
\[
\delta_0
=
\frac{\sigma\eps}{64(\sigma+RL)}
\le
\frac{\eps}{64}
\]
and
\[
\eta
=
\frac{L\eps}{64(\sigma+RL)}
\le
\frac{\eps}{64R}.
\]
Because $\lambda=\eps/(16R)$, the last quantity equals $\lambda/4$.
\end{proof}

The final deterministic lemma explains why the empirical recursion works in an arbitrary Banach norm. The Tikhonov gap dominates empirical expansiveness along successive generated pairs, and a one-step lookahead turns displacement contraction into a residual bound.

\begin{lemma}[Native-norm Tikhonov dynamics]
\label{lem:tikhonov-dynamics}
Assume $\chiPi(q,\pi)\le a$ and that all empirical-operator evaluations in \cref{alg:ert} are exact. Then the safeguard is inactive and, for every $k=0,1,\dots,K+1$,
\begin{equation}
\norm{z_k-x^\star}
\le
R+\frac{\delta_0}{\lambda}
\le
\frac{5R}{4},
\qquad
\norm{z_k-x_0}\le\frac{9R}{4}<3R.
\label{eq:invariant-radius}
\end{equation}
If $d_k=z_k-z_{k-1}$ for $k\ge1$, then
\begin{equation}
\norm{d_1}\le3R,
\qquad
\norm{d_{k+1}}
\le
\varrho\norm{d_k},
\qquad
\varrho\defeq\frac{1+\eta}{1+\lambda}
\le1-\frac{\lambda}{2}.
\label{eq:displacement-contraction}
\end{equation}
Consequently,
\begin{equation}
\norm{d_{K+1}}\le\frac{\eps}{8},
\label{eq:last-displacement}
\end{equation}
and the returned point satisfies the stronger good-event bound
\begin{equation}
\norm{z_K-Tz_K}\le\frac{9\eps}{32}.
\label{eq:good-residual}
\end{equation}
\end{lemma}

\begin{proof}
We first prove the invariant radius by induction. At $k=0$, $z_0=x_0$, so \eqref{eq:radius} gives
\[
\norm{z_0-x^\star}\le R\le R+\frac{\delta_0}{\lambda}.
\]
Assume the first bound in \eqref{eq:invariant-radius} holds at index $k$. Before safeguarding, the update is
\[
\widetilde z_{k+1}=\frac{T_qz_k+\lambda x_0}{1+\lambda}.
\]
Since $Tx^\star=x^\star$, the pointwise perturbation bound in \cref{lem:empirical-perturbation} and non-expansiveness of $T$ imply
\begin{align*}
\norm{\widetilde z_{k+1}-x^\star}
&=
\frac1{1+\lambda}
\norm{T_qz_k-Tx^\star+\lambda(x_0-x^\star)}\\
&\le
\frac1{1+\lambda}
\left(
\norm{T_qz_k-Tz_k}
+
\norm{Tz_k-Tx^\star}
+
\lambda\norm{x_0-x^\star}
\right)\\
&\le
\frac{\delta_0+\norm{z_k-x^\star}+\lambda R}{1+\lambda}\\
&\le
\frac{\delta_0+R+\delta_0/\lambda+\lambda R}{1+\lambda}\\
&=
R+\frac{\delta_0}{\lambda}.
\end{align*}
By \eqref{eq:delta-eta},
\[
\frac{\delta_0}{\lambda}
\le
\frac{\eps/64}{\eps/(16R)}
=
\frac{R}{4}.
\]
Therefore
\[
\norm{\widetilde z_{k+1}-x_0}
\le
\norm{\widetilde z_{k+1}-x^\star}
+
\norm{x^\star-x_0}
\le
\frac{5R}{4}+R
=
\frac{9R}{4}
<3R.
\]
The radial safeguard is thus the identity, so $z_{k+1}=\widetilde z_{k+1}$. This closes the induction and proves \eqref{eq:invariant-radius}.

We next control successive displacements. Since $z_0=x_0$ and the safeguard is inactive,
\begin{align*}
\norm{d_1}
&=
\frac1{1+\lambda}\norm{T_qx_0-x_0}\\
&\le
\norm{Tx_0-x_0}
+
\norm{T_qx_0-Tx_0}\\
&\le
2R+\delta_0
<3R,
\end{align*}
where the deterministic residual bound in \cref{lem:basic-deterministic} and \eqref{eq:delta-eta} were used.

For $k\ge1$, subtract the exact unguarded recursions at indices $k$ and $k-1$:
\[
(1+\lambda)(z_{k+1}-z_k)=T_qz_k-T_qz_{k-1}.
\]
The pair $(z_k,z_{k-1})$ is an explicit generated same-state query, so \cref{lem:empirical-perturbation} gives
\[
\norm{d_{k+1}}
\le
\frac{1+\eta}{1+\lambda}\norm{d_k}
=
\varrho\norm{d_k}.
\]
It remains to bound $\varrho$. Since $0<\eps<2R$, $\lambda=\eps/(16R)<1/8$. Since $\eta\le\lambda/4$,
\begin{align*}
1-\varrho
&=
\frac{\lambda-\eta}{1+\lambda}\\
&\ge
\frac{3\lambda/4}{1+1/8}
=
\frac{2\lambda}{3}
\ge
\frac{\lambda}{2}.
\end{align*}
Hence $\varrho\le1-\lambda/2\le e^{-\lambda/2}$. Iterating the displacement recursion gives
\[
\norm{d_{K+1}}
\le
3R\exp\left(-\frac{\lambda K}{2}\right).
\]
The definition of $K$ implies
\[
\exp\left(-\frac{\lambda K}{2}\right)
\le
\exp\left(-\log\frac{24R}{\eps}\right)
=
\frac{\eps}{24R},
\]
so \eqref{eq:last-displacement} follows.

Finally, the exact lookahead update at index $K$ is
\[
(1+\lambda)z_{K+1}=T_qz_K+\lambda x_0.
\]
Therefore
\begin{align*}
z_K-Tz_K
&=
z_K-T_qz_K+(T_q-T)z_K\\
&=
z_K-(1+\lambda)z_{K+1}+\lambda x_0+(T_q-T)z_K\\
&=
-(z_{K+1}-z_K)+\lambda(x_0-z_{K+1})+(T_q-T)z_K.
\end{align*}
Taking norms and using \eqref{eq:last-displacement}, \eqref{eq:invariant-radius}, and \eqref{eq:good-constants},
\begin{align*}
\norm{z_K-Tz_K}
&\le
\norm{d_{K+1}}
+
\lambda\norm{x_0-z_{K+1}}
+
\norm{(T_q-T)z_K}\\
&\le
\frac{\eps}{8}
+
\frac{\eps}{16R}\frac{9R}{4}
+
\frac{\eps}{64}\\
&=
\frac{8\eps}{64}+\frac{9\eps}{64}+\frac{\eps}{64}
=
\frac{9\eps}{32}.
\end{align*}
This proves \eqref{eq:good-residual}.
\end{proof}

We can now state and prove the main guarantee. The theorem separates the two sources of transition cost: estimating the stationary mixture and repeatedly covering the empirical support during the deterministic solve.

\begin{theorem}[High-probability Banach guarantee]
\label{thm:hp-main}
Suppose \cref{ass:nonexpansive,ass:radius,ass:chain,ass:oracle,ass:regularity} hold and $A_R>0$. Let $0<\eps<2R$ and $\del\in(0,1/2)$, and run \cref{alg:ert}. Then, with probability at least $1-\del$,
\begin{equation}
\norm{\widehat x-T\widehat x}\le\eps.
\label{eq:hp-residual}
\end{equation}
The number of Markov transitions is deterministically bounded by
\begin{equation}
N_{\mathrm{tr}}\le M+(K+1)B,
\label{eq:exact-transition-count}
\end{equation}
and the number of exact-state component evaluations satisfies
\begin{equation}
N_H\le|\widehat\Sset|(2K+1)\le m(2K+1).
\label{eq:H-count}
\end{equation}
More explicitly,
\begin{align}
N_{\mathrm{tr}}
&=
O\!\left(
\frac{U^2m(\sigma+RL)^2}{\pimin\eps^2}
\log\frac{m}{\del}
+
\frac{U\sqrt m(\sigma+RL)}{\sqrt{\pimin}\eps}
\right)
\notag\\
&\quad+
O\!\left(
\frac{t_{\mathrm{cov}}R}{\pimin\eps}
\log\frac{24R}{\eps}
\log\frac{24mR}{\del\eps}
\right).
\label{eq:hp-complexity-expanded}
\end{align}
The leading occupation term scales as $\eps^{-2}$; the remaining displayed terms scale as $\eps^{-1}$ up to logarithms. Consequently, for fixed problem and chain constants,
\begin{equation}
N_{\mathrm{tr}}=\widetO(\eps^{-2}).
\label{eq:hp-complexity-simple}
\end{equation}
\end{theorem}

\begin{proof}
Let
\[
\cE_{\mathrm{occ}}\defeq\{\chiPi(q,\pi)\le a\}
\]
and let $\cE_{\mathrm{cov}}$ be the event that all $K+1$ cover blocks contain every empirical-support state at the prescribed checkpoints. By \cref{lem:occupation-concentration},
\[
\Pp(\cE_{\mathrm{occ}})\ge1-\frac{\del}{2}.
\]
By \cref{lem:exact-cover},
\[
\Pp(\cE_{\mathrm{cov}})\ge1-\frac{\del}{2}.
\]
The union bound gives
\begin{equation}
\Pp(\cE_{\mathrm{occ}}\cap\cE_{\mathrm{cov}})
\ge1-\del.
\label{eq:joint-good-prob}
\end{equation}
On this joint event, \cref{lem:empirical-perturbation} applies to every generated point and successive pair, and every empirical-operator value is computed exactly. Hence \cref{lem:tikhonov-dynamics} yields
\[
\norm{\widehat x-T\widehat x}
=
\norm{z_K-Tz_K}
\le
\frac{9\eps}{32}
<\eps,
\]
which proves \eqref{eq:hp-residual}.

The occupation phase uses exactly $M$ transitions. The fixed-point phase uses at most $K+1$ cover blocks of deterministic length $B$; if a block fails, the algorithm stops earlier. Therefore
\[
N_{\mathrm{tr}}\le M+(K+1)B.
\]
At $k=0$, every empirical-support state triggers one evaluation of $H(z_0,s)$. At each $k=1,\dots,K$, it triggers at most two evaluations, at $z_k$ and $z_{k-1}$. Thus
\[
N_H\le|\widehat\Sset|(2K+1)\le m(2K+1).
\]

It remains to expand the transition count. Since $r=a\sqrt{\pimin/m}$, \eqref{eq:M} gives
\begin{align*}
M
&\le
1+
\frac{4U}{a}\sqrt{\frac{m}{\pimin}}
+
\frac{32U^2m}{a^2\pimin}\log\frac{4m}{\del}\\
&=
O\!\left(
\frac{U\sqrt m(\sigma+RL)}{\sqrt{\pimin}\eps}
+
\frac{U^2m(\sigma+RL)^2}{\pimin\eps^2}
\log\frac{m}{\del}
\right),
\end{align*}
where numerical constants from $a=\eps/[64(\sigma+RL)]$ are absorbed into $O(\cdot)$.

The definition $\lambda=\eps/(16R)$ and \eqref{eq:K} imply
\begin{equation}
K+1
=
O\!\left(
\frac{R}{\eps}\log\frac{24R}{\eps}
\right).
\label{eq:K-expanded}
\end{equation}
Similarly, \eqref{eq:B} gives
\begin{align*}
B
&=
t_{\mathrm{cov}}
\left\lceil
\frac{2}{\pimin}\log\frac{2m(K+1)}{\del}
\right\rceil\\
&=
O\!\left(
\frac{t_{\mathrm{cov}}}{\pimin}
\log\frac{24mR}{\del\eps}
\right),
\end{align*}
where \eqref{eq:K-expanded} was used inside the logarithm. Multiplying the bounds for $K+1$ and $B$, then adding the occupation cost, proves \eqref{eq:hp-complexity-expanded}. Its leading occupation term has accuracy exponent $2$, while the second occupation term and the cover-solve term have exponent $1$; this proves \eqref{eq:hp-complexity-simple}.
\end{proof}

The high-probability theorem leaves slack on the good event, and radial safeguarding turns this slack into the following expectation guarantee.

\begin{corollary}[Expected residual]
\label{cor:expected-main}
Under the assumptions of \cref{thm:hp-main}, let $0<\eps<2R$ and run \cref{alg:ert} with
\begin{equation}
\del=\frac{\eps}{32R}.
\label{eq:delta-expected}
\end{equation}
This choice satisfies $0<\del<1/16<1/2$. Then
\begin{equation}
\E\norm{\widehat x-T\widehat x}\le\eps,
\label{eq:expected-residual}
\end{equation}
and
\begin{equation}
N_{\mathrm{tr}}
=
\widetO\!\left(
\frac{U^2m(\sigma+RL)^2}{\pimin\eps^2}
+
\frac{t_{\mathrm{cov}}R}{\pimin\eps}
\right).
\label{eq:expected-complexity}
\end{equation}
If $\eps\ge2R$, returning $x_0$ already meets the target.
\end{corollary}

\begin{proof}
Assume first that $0<\eps<2R$, and let
\[
\cE=\cE_{\mathrm{occ}}\cap\cE_{\mathrm{cov}}.
\]
With \eqref{eq:delta-expected}, \eqref{eq:joint-good-prob} gives
\[
\Pp(\cE^c)\le\frac{\eps}{32R}.
\]
On $\cE$, \cref{lem:tikhonov-dynamics} gives
\[
\norm{\widehat x-T\widehat x}\le\frac{9\eps}{32}.
\]
On $\cE^c$, the algorithm either returns $x_0$ after a cover failure or returns a safeguarded iterate in $\Bball(x_0,3R)$. In both cases,
\[
\norm{\widehat x-x_0}\le3R.
\]
The residual-to-fixed-point bound in \cref{lem:basic-deterministic} implies
\begin{align*}
\norm{\widehat x-T\widehat x}
&\le2\norm{\widehat x-x^\star}\\
&\le2\norm{\widehat x-x_0}+2\norm{x_0-x^\star}\\
&\le6R+2R
=8R.
\end{align*}
Therefore
\begin{align*}
\E\norm{\widehat x-T\widehat x}
&\le
\frac{9\eps}{32}\Pp(\cE)
+8R\Pp(\cE^c)\\
&\le
\frac{9\eps}{32}
+8R\frac{\eps}{32R}\\
&=
\frac{17\eps}{32}
<\eps.
\end{align*}
This proves \eqref{eq:expected-residual}. Substituting $\del=\eps/(32R)$ into \eqref{eq:hp-complexity-expanded} changes only logarithmic factors and gives \eqref{eq:expected-complexity}.

If $\eps\ge2R$, \cref{lem:basic-deterministic} gives $\norm{x_0-Tx_0}\le2R\le\eps$, so no transitions are needed.
\end{proof}

The following specialization matches the Euclidean-output moment conditions used in the closest Banach PAGE--Halpern analysis.

\begin{corollary}[Finite-dimensional Banach specialization]
\label{cor:finite-dimensional}
Let $\cX=\R^d$ carry an arbitrary norm $\norm{\cdot}$. Suppose $T$ is non-expansive in this norm, \cref{ass:radius,ass:chain,ass:oracle} hold, and every generated point and pair satisfy
\begin{align}
\sum_s\pi(s)\norm{H(x,s)-Tx}_2^2&\le\sigma_T^2,
\label{eq:prior-point}\\
\sum_s\pi(s)\norm{H(x,s)-H(z,s)-(Tx-Tz)}_2^2
&\le L_T^2\norm{x-z}^2.
\label{eq:prior-diff}
\end{align}
Then \cref{cor:expected-main} applies with
\[
\sigma=\mu_{\norm{\cdot}}\sigma_T,
\qquad
L=\mu_{\norm{\cdot}}L_T.
\]
In particular,
\begin{equation}
N_{\mathrm{tr}}
=
\widetO\!\left(
\frac{U^2m\mu_{\norm{\cdot}}^2(\sigma_T+RL_T)^2}{\pimin\eps^2}
+
\frac{t_{\mathrm{cov}}R}{\pimin\eps}
\right).
\label{eq:finite-dimensional-complexity}
\end{equation}
Thus the leading target-accuracy exponent is $2$ in every finite-dimensional Banach geometry.
\end{corollary}

\begin{proof}
For every $v\in\R^d$, $\norm{v}\le\mu_{\norm{\cdot}}\norm{v}_2$. Hence, for every generated point $x$,
\begin{align*}
\sum_s\pi(s)\norm{H(x,s)-Tx}^2
&\le
\mu_{\norm{\cdot}}^2
\sum_s\pi(s)\norm{H(x,s)-Tx}_2^2\\
&\le
\mu_{\norm{\cdot}}^2\sigma_T^2.
\end{align*}
Likewise, for every generated pair $(x,z)$,
\begin{align*}
&\sum_s\pi(s)
\norm{H(x,s)-H(z,s)-(Tx-Tz)}^2\\
&\quad\le
\mu_{\norm{\cdot}}^2
\sum_s\pi(s)
\norm{H(x,s)-H(z,s)-(Tx-Tz)}_2^2\\
&\quad\le
\mu_{\norm{\cdot}}^2L_T^2\norm{x-z}^2.
\end{align*}
Thus \cref{ass:regularity} holds with the stated constants. Applying \cref{cor:expected-main} and using
\[
\sigma+RL
=
\mu_{\norm{\cdot}}(\sigma_T+RL_T)
\]
gives \eqref{eq:finite-dimensional-complexity}.
\end{proof}

\begin{remark}[Comparison with streaming PAGE--Halpern]
Under the continuing finite-state exact-state multi-point model and \eqref{eq:prior-point}--\eqref{eq:prior-diff}, \citet{kayaEtAl2026} obtain leading transition dependence $\widetO(\eps^{-3})$ with a streaming PAGE--Halpern recursion. \Cref{cor:finite-dimensional} improves the accuracy exponent to $2$ by reconstructing the empirical operator and applying the safeguarded Tikhonov recursion.
\end{remark}

\subsection{Lower bound}
\label{subsec:lower}

The lower bound isolates the cost of learning the stationary mixture. It holds in one dimension with i.i.d. states and unrestricted same-state multi-point queries, and yields both fixed-confidence and expected-residual lower bounds. Since constant operators form a subclass of non-expansive maps, this mean-estimation reduction suffices for a minimax lower bound over the full class.

\begin{theorem}[Fixed-confidence and expected information-theoretic lower bounds]
\label{thm:lower-bound}
Let $c_0=1/16$ and $c_1=1/1024$. For every $0<\eps\le c_0$, let an adaptive randomized algorithm observe at most
\[
n\le c_1\eps^{-2}
\]
Markov transitions, make arbitrary same-state multi-point queries, and output a point $\widehat x$. Then there exists a one-dimensional instance satisfying \cref{ass:nonexpansive,ass:radius,ass:chain,ass:oracle,ass:regularity}, with
\[
x_0=0,
\quad R=1,
\quad m=2,
\quad \pimin=\frac38,
\quad \Cmix=1,
\quad \rho=\frac12,
\quad \sigma=1,
\quad L=0,
\]
for which
\begin{equation}
\Pp\!\left(\abs{\widehat x-T\widehat x}>\eps\right)
\ge
\Pp\!\left(\abs{\widehat x-T\widehat x}\ge4\eps\right)
\ge
\frac38,
\label{eq:lower-probability}
\end{equation}
and consequently
\begin{equation}
\E\abs{\widehat x-T\widehat x}
\ge
\frac{3\eps}{2}
>
\eps.
\label{eq:lower-expectation}
\end{equation}
Consequently, every uniform residual guarantee with failure probability $\del<3/8$, and every uniform expected-residual guarantee at target $\eps$, requires $\Omega(\eps^{-2})$ transitions.
\end{theorem}

\begin{proof}
Let $\cX=\R$ with the absolute-value norm, choose $x_0=0$ and $R=1$, and, for $\theta\in\{-4\eps,4\eps\}$, define the constant operator
\[
T_\theta(x)=\theta,
\qquad x\in\R.
\]
It is $0$-Lipschitz, hence non-expansive, and its unique fixed point is $\theta$. Since $\eps\le1/16$, $\abs{\theta}\le1/4<R$, so \cref{ass:radius} holds with the same universal radius under both hypotheses.

Let $\Sset=\{-1,1\}$ and take the parameter-independent initial state $Y_0=1$. Define a time-homogeneous transition kernel with identical rows
\begin{equation}
P_\theta(y,1)=\frac12+\frac{\theta}{2},
\qquad
P_\theta(y,-1)=\frac12-\frac{\theta}{2},
\qquad y\in\Sset.
\label{eq:lower-chain}
\end{equation}
Thus $Y_1,Y_2,\dots$ are i.i.d. under each hypothesis. For $\eps\le1/16$, all stationary probabilities lie in $[3/8,5/8]$. The chain is irreducible and aperiodic and satisfies \cref{ass:chain}, under both hypotheses, with $m=2$, $\pimin=3/8$, $\Cmix=1$, and $\rho=1/2$.

Define the same component map under both hypotheses by
\[
H(x,y)=y.
\]
Then
\begin{align*}
\E_\theta[H(x,Y)]
&=
\left(\frac12+\frac{\theta}{2}\right)
-
\left(\frac12-\frac{\theta}{2}\right)\\
&=\theta
=T_\theta(x).
\end{align*}
The response is independent of the query point and equals the already observed state. Hence arbitrary same-state multi-point queries reveal no information beyond the state sequence. The centered same-state difference is identically zero, so \eqref{eq:diff-moment} holds with $L=0$. Moreover,
\[
\sum_{y\in\{-1,1\}}\pi_\theta(y)\abs{y-\theta}^2
=
1-\theta^2
\le1,
\]
so \eqref{eq:point-moment} holds with the universal constant $\sigma=1$.

Write
\[
p_+=\frac12+2\eps,
\qquad
p_-=\frac12-2\eps
\]
for the Bernoulli laws of the informative state under $\theta_+=4\eps$ and $\theta_-=-4\eps$. The Bernoulli KL bound in \cref{lem:testing} gives
\begin{equation}
\KL(\Ber(p)\|\Ber(q))
\le
\frac{(p-q)^2}{q(1-q)}.
\label{eq:bernoulli-kl}
\end{equation}
Since $p_+-p_-=4\eps$ and $p_-(1-p_-)\ge15/64$ for $\eps\le1/16$,
\begin{equation}
\KL(\Ber(p_+)\|\Ber(p_-))
\le
\frac{16\eps^2}{15/64}
\le
128\eps^2.
\label{eq:one-step-kl}
\end{equation}

Let $Q_+^n$ and $Q_-^n$ be the laws of the full adaptive transcript, including internal randomness, chosen queries, observed states, oracle responses, the stopping decision, and the output. An algorithm using at most $n$ transitions is a measurable function of its independent random seed and the first $n$ informative states; the chosen queries and deterministic oracle responses cannot add information beyond those states. Therefore the adaptive-transcript bound in \cref{lem:testing} gives
\begin{equation}
\KL(Q_+^n\|Q_-^n)
\le
n\KL(\Ber(p_+)\|\Ber(p_-))
\le
128n\eps^2.
\label{eq:transcript-kl}
\end{equation}
Pinsker's inequality in \cref{lem:testing} and $n\le(1024\eps^2)^{-1}$ yield
\begin{equation}
\norm{Q_+^n-Q_-^n}_{\TV}
\le
\sqrt{\frac12\KL(Q_+^n\|Q_-^n)}
\le
8\sqrt n\,\eps
\le
\frac14.
\label{eq:pinsker-lb}
\end{equation}

Define a test that selects $\theta_+$ when $\widehat x\ge0$ and $\theta_-$ otherwise. By the binary-testing identity in \cref{lem:testing}, every test between $Q_+^n$ and $Q_-^n$ under equal priors has average error at least
\[
\frac{1-\norm{Q_+^n-Q_-^n}_{\TV}}{2}
\ge
\frac{1-1/4}{2}
=
\frac38.
\]
Hence, under at least one of the two hypotheses, the sign test errs with probability at least $3/8$. On a sign error,
\[
\abs{\widehat x-\theta}\ge4\eps.
\]
Since $T_\theta\widehat x=\theta$, this proves \eqref{eq:lower-probability}. Integrating the same event gives
\[
\E_\theta\abs{\widehat x-T_\theta\widehat x}
\ge
4\eps\cdot\frac38
=
\frac{3\eps}{2},
\]
which proves \eqref{eq:lower-expectation}.
\end{proof}

\section{Conclusion}
\label{sec:conclusion}

We obtain $\widetO(\eps^{-2})$ transition complexity for non-expansive fixed-point computation in arbitrary Banach spaces under the finite-state exact-state Markov oracle. The method estimates the stationary law once, reconstructs the empirical operator through support-cover blocks, and chooses a Tikhonov gap that dominates empirical expansiveness along generated pairs. Matching one-dimensional lower bounds prove that the accuracy exponent is minimax optimal at constant confidence and in expected residual.

Several directions remain open. The most immediate is to obtain the same exponent with a genuinely streaming algorithm that does not enumerate or repeatedly cover the empirical support, especially in native nonsmooth norms. A second question is whether conditional component noise can be incorporated without returning to third-power complexity. A third is to improve or characterize the dependence on rare-state and cover parameters, which can dominate the practical cost even though they do not change the exponent in $\eps$. It is also important to develop adaptive schedules that do not require prior knowledge of the anchor radius, stationary-mass lower bound, or mixing constants, and to understand which parts of the empirical-reconstruction idea extend to structured infinite or continuous state spaces.

\appendix
\section{Preliminaries and Background Results}
\label{app:background}

We collect the deterministic and probabilistic facts used in the main proofs.

\begin{lemma}[Basic deterministic bounds]
\label{lem:basic-deterministic}
Under \cref{ass:nonexpansive,ass:radius}, for every $x\in\cX$,
\begin{equation}
\norm{x-Tx}\le2\norm{x-x^\star}.
\label{eq:residual-vs-fix}
\end{equation}
In particular,
\begin{equation}
\norm{x_0-Tx_0}\le2R.
\label{eq:anchor-residual}
\end{equation}
Moreover, for every $r>0$ and every $x\in\cX$,
\begin{equation}
\norm{\clip_{x_0,r}(x)-x_0}\le r,
\label{eq:safeguard-radius}
\end{equation}
and the safeguard is the identity whenever $\norm{x-x_0}\le r$.
\end{lemma}

\begin{proof}
Since $Tx^\star=x^\star$ and $T$ is non-expansive,
\begin{align*}
\norm{x-Tx}
&\le
\norm{x-x^\star}+\norm{Tx^\star-Tx}\\
&\le
\norm{x-x^\star}+\norm{x^\star-x}\\
&=
2\norm{x-x^\star}.
\end{align*}
Taking $x=x_0$ and using \eqref{eq:radius} gives \eqref{eq:anchor-residual}.

For the safeguard, the claim is immediate when $x=x_0$. Otherwise, set
\[
\alpha=\min\left\{1,\frac{r}{\norm{x-x_0}}\right\}.
\]
Then
\[
\clip_{x_0,r}(x)-x_0=\alpha(x-x_0),
\]
so
\[
\norm{\clip_{x_0,r}(x)-x_0}
=
\alpha\norm{x-x_0}
=
\min\{\norm{x-x_0},r\}
\le r.
\]
If $\norm{x-x_0}\le r$, then $\alpha=1$, proving that the safeguard is the identity.
\end{proof}

\begin{lemma}[Total variation duality]
\label{lem:tv-duality}
With our convention $\norm{\nu-\nu'}_{\TV}=\sup_A\abs{\nu(A)-\nu'(A)}$, every bounded scalar function $f$ satisfies
\begin{equation}
\abs{\int f\,d(\nu-\nu')}
\le
2\norm{f}_\infty\norm{\nu-\nu'}_{\TV}.
\label{eq:tv-duality}
\end{equation}
\end{lemma}
This is the standard dual representation of total variation; see, for example, \citet{tsybakov2009}.

\begin{lemma}[Conditional Azuma--Hoeffding]
\label{lem:conditional-azuma}
Let $(D_t)_{t=1}^M$ be a real martingale-difference sequence relative to a filtration extending $\cF_0$, and suppose $\abs{D_t}\le c$ almost surely. Then, for every $u>0$,
\begin{equation}
\Pp\left(
\abs{\sum_{t=1}^M D_t}\ge u
\,\middle|\,
\cF_0
\right)
\le
2\exp\left(-\frac{u^2}{2Mc^2}\right)
\label{eq:azuma-background}
\end{equation}
almost surely.
\end{lemma}
This conditional form follows from the usual exponential-supermartingale proof; see \citet{boucheronLugosiMassart2013}. We use it only with $c=2U$.

\begin{lemma}[Testing inequalities]
\label{lem:testing}
For probability laws $P,Q$, Pinsker's inequality gives
\begin{equation}
\norm{P-Q}_{\TV}
\le
\sqrt{\frac12\KL(P\|Q)},
\label{eq:pinsker-background}
\end{equation}
and the minimum average error of a test between $P$ and $Q$ under equal priors is $(1-\norm{P-Q}_{\TV})/2$. For an adaptive transcript obtained measurably from a common independent seed and $n$ i.i.d. observations with laws $P_+$ or $P_-$, the corresponding transcript laws $Q_+^n,Q_-^n$ satisfy $\KL(Q_+^n\|Q_-^n)\le n\KL(P_+\|P_-)$ by the chain rule for KL divergence and data processing. Finally, for every $p,q\in(0,1)$,
\begin{equation}
\KL(\Ber(p)\|\Ber(q))
\le
\frac{(p-q)^2}{q(1-q)}.
\label{eq:bernoulli-background}
\end{equation}
\end{lemma}
These standard facts can be found, for example, in \citet{tsybakov2009}.

{\small
\setlength{\bibsep}{0pt plus 0.2ex}
\bibliographystyle{plainnat}
\bibliography{refs}
}

\end{document}